\documentclass[a4paper,12pt]{amsart}

\usepackage[
hmarginratio={1:1},
vmarginratio={1:1},
textwidth=15cm,      
textheight=21cm,		
heightrounded,          
]{geometry}

\usepackage[utf8]{inputenc}
\usepackage[UKenglish]{babel}
\usepackage{csquotes}
\usepackage{graphicx}
\usepackage[pagebackref=false]{hyperref}
\usepackage{amsfonts, amstext, amsmath, amsthm, amscd, amssymb}
\usepackage[sc]{mathpazo}
\usepackage{mathtools}
\usepackage[dvipsnames]{xcolor}
\usepackage{tikz}
\usepackage{tikz-cd}
\usetikzlibrary{positioning}
\usepackage{float}
\usepackage{svg}
\usepackage{enumitem}
\usepackage{listings}
\usepackage[
    backend=biber,
    style=alphabetic,
    sorting=nyt,
	  maxnames=10,
    maxalphanames=5,
    url=false,
    isbn=false,
	  doi=false,
]{biblatex}
\hypersetup{
  colorlinks=true,
  linkcolor=blue,
  citecolor=blue,
  urlcolor=blue,
}

\numberwithin{equation}{section}

\theoremstyle{plain}
\newtheorem{theorem}{Theorem}[section]
\newtheorem{theoremalphabetic}{Theorem}

\newtheorem{proposition}[theorem]{Proposition}

\newtheorem{corollary}[theorem]{Corollary}

\theoremstyle{definition}
\newtheorem{definition}[theorem]{Definition}

\newtheorem{remark}[theorem]{Remark}

\newtheorem*{remark2}{Remark}

\newcommand{\variable}{}
\theoremstyle{plain}
\newtheorem*{thm_again*}{Theorem~\ref*{\variable}}
\newenvironment{thm_again}[2]
 {
  \renewcommand{\variable}{#1}
  \begin{thm_again*}[#2]
  }
 {
  \end{thm_again*}
  }

\renewcommand{\S}{\mathbb{S}}
\newcommand{\Z}{\mathbb{Z}}
\newcommand{\R}{\mathbb{R}}

\newcommand{\B}{\mathbb{B}}
\newcommand{\tr}{\triangleright}
\newcommand{\tl}{\triangleleft}
\renewcommand{\epsilon}{\varepsilon}
\renewcommand{\phi}{\varphi}

\DeclareMathOperator{\col}{Col}

\DeclareMathOperator{\sgn}{sgn}
\DeclareMathOperator{\inn}{Inn}
\DeclareMathOperator{\sym}{Sym}
\DeclareMathOperator{\FR}{\mathcal{FR}}
\DeclareMathOperator{\tlk}{Tlk}
\DeclareMathOperator{\lk}{lk}
\DeclareMathOperator{\dlk}{dlk}

\begin{document}

\title{Quandle link-homotopy invariants of surfaces}
\author{Luka Marčič}
\address{University of Ljubljana, Faculty of Mathematics and Physics, Jadranska ulica 19, 1000 Ljubljana, Slovenia}
\email{\href{mailto:luka.marcic@fmf.uni-lj.si}{luka.marcic@fmf.uni-lj.si}}
\date{\today}

\begin{abstract}
  	We define new link-homotopy invariant versions of the fundamental quan\-dle, quandle colouring invariants and
    quandle $3$-cocycle invariants of surface links, as well as a new state-sum invariant
    using singular points, and discuss their relations with other known link-homotopy invariants.
\end{abstract}

\maketitle

\section*{Introduction}

The notion of link-homotopy was first introduced by Milnor in 1954~\cite{Milnor} for classical links, that is,
embeddings $\S^1 \sqcup \dots \sqcup \S^1 \hookrightarrow \S^3$. It is a
coarser equivalence relation than ambient isotopy, allowing strands belonging to the same component to pass
through one another. Since then, it has remained an active area of study.

The generalization to higher dimensions studies link maps, continuous maps between two manifolds that map
connected components disjointly, with link-homotopy defined as homotopy through link maps. This generalization
first appeared in the 1980s articles by Massey and Rolfsen~\cite{Massey_Rolfsen} and Fenn and Rolfsen~\cite{Fenn_Rolfsen};
the former posed the problem, 
later known as the Massey-Rolfsen problem, of showing that any embedding
$\S^2 \sqcup \S^2 \hookrightarrow \R^4$ is link-ho\-mo\-to\-pi\-cally trivial, while the latter exhibited 
an immersion $\S^2 \sqcup \S^2 \looparrowright \R^4$, now known as the Fenn-Rolfsen link, which is not.
The Massey-Rolfsen problem was solved a decade later, in 1999, by Bartels and Teichner~\cite{Bartels_Teichner}, 
who in fact showed that, astonishingly, every embedding $\S^2 \sqcup \dots \sqcup \S^2 \hookrightarrow \R^4$ of any
number of $2$-spheres is link-homotopically trivial. In 2019, Schneiderman and Teichner then used
an invariant introduced by Kirk~\cite{Kirk}
in 1988 to classify link maps $\S^2 \sqcup \S^2 \to \R^4$ up to link-homotopy.
In a somewhat different direction, in 2017, Audoux, Meilhan and Wagner~\cite{Audoux_Meilhan_Wagner} combinatorially
described link-homotopy of (arbitrary genera) surfaces in $\R^4$ and, in a recent preprint,
Audoux, Meilhan and Yasuhara~\cite{Audoux_Meilhan_Yasuhara} defined analogues of Milnor's invariants for these surfaces.

A difficulty in studying surfaces up to link-homotopy lies in the scarcity of known invariants;
a recent survey written by Powell~\cite{Powell} lists only the higher-dimensional Milnor invariants and the Kirk invariant.
The main goal of this paper is to provide a powerful, yet flexible toolbox of 
combinatorially-defined link-homotopy invariants using quandles.

Quandles were introduced independently in the 1980s by Joyce~\cite{Joyce} and Matveev~\cite{Matveev}  in order
to study classical links. Roughly speaking, they are an algebraic structure whose axioms encode the combinatorics
of Reidemeister moves of classical link diagrams. From the late 1990s onwards, they have been used extensively
in the study of knotted surfaces, owing both to the increased algebraic understanding of quandles and to
increased prevalence of diagrammatic methods used in the study of surface-links. The most basic of the quandle invariants are
the fundamental quandle, which is defined analogously to (and
recovers) the fundamental group, and the quandle colouring invariants that come from it. 
In 2003~\cite{Carter_Jelsovsky_Kamada_Langford_Saito}, Carter, Jelsovsky, Kamada,
Langford and Saito defined enhancements of the colouring invariants, called the cocycle invariants, which are modelled
after the gauge-theoretic state-sum invariants. These have turned out to be incredibly
powerful and have been a subject of thorough study ever since their introduction.

The results of this paper come in the form of three main theorems defining the invariants, 
an extended example and a comparison to known invariants. The first theorem gives
a link-homotopy invariant version of the fundamental quandle, called the reduced fundamental quandle, defined
as the fundamental quandle modulo the relations $x \tl \phi(x) = x$ for all elements $x \in X$ and inner
automorphisms $\phi \in \inn(X)$.

\begin{theoremalphabetic}
  \label{thm:reduced_quandle}

  Let $\Sigma$ be an immersed surface-link in $\R^4$ and let $Q(\Sigma)$ be its fundamental quandle.
  Then the reduced quandle $RQ(\Sigma)$ is a link-homotopy invariant.
\end{theoremalphabetic}

The second theorem gives sufficient conditions for cocycle invariants to be invariants of link-homotopy as well.

\begin{theoremalphabetic}
  \label{thm:homotopy_cocycles}
  Let $\Sigma$ be a (self-intersecting) immersed surface-link in $\R^4$, 
  let $G$ be an abelian group and let $X$ be a finite quasi-trivial quandle. 
  Let $\theta \in Z^3_Q(X;G)$ be a $3$-cocycle
  satisfying $\theta(x, \phi(x), y) = -\theta(\phi(x), x, y)$ and $\theta(y, x, \phi(x)) = -\theta(y, \phi(x), x)$ for every $x,y \in X$ and
  $\phi \in \inn(X)$. Then the cocycle invariant $\Phi_{\theta}(\Sigma)$ is a link-homotopy invariant. 
\end{theoremalphabetic}

The third establishes link-homotopy invariance of the newly defined quandle singularity invariants, which are
multisets of values of a weighted sum over the set of singular points. As such, they are necessarily trivial for
embedded surface-links.

\begin{theoremalphabetic}
  \label{thm:singularity_invariants}
  The quandle singularity invariant $\Psi_{\rho}(\Sigma_i)$ is a link-homotopy invariant.
\end{theoremalphabetic}

\begin{remark2}
  We note that
  Hughes~\cite{Hughes}, Inoue~\cite{Inoue} and Elhamdadi, Liu and Nelson~\cite{Elhamdadi_Liu_Nelson}
  all studied quandle link-homotopy invariants of classical links, but that, as far as the author is aware, so far, such study hadn't yet
  been applied to knotted surfaces.
\end{remark2}

\begin{remark2}
  It is known, due to Bartels and Teichner (see theorem~$5$ in~\cite{Bartels_Teichner}), that any two
  concordant embedded surfaces in $\R^4$ are also link-homotopic. The link-homotopy invariants of embedded surfaces
  presented in this paper are therefore also concordance invariants.
\end{remark2}

The paper is organized as follows: section~\ref{sec:preliminaries} introduces all the required terminology and
constructions, starting with link maps, link-homotopy and broken surface diagrams, and ending with quandles. Section~\ref{sec:invariants}
proves theorems~\ref{thm:reduced_quandle} and~\ref{thm:homotopy_cocycles}, then defines
the singularity invariants and proves theorem~\ref{thm:singularity_invariants}. 
Section~\ref{sec:example} gives an example of a computation
(and demonstration of non-triviality) of the quandle link-homotopy invariants introduced in the previous section using the
Fenn-Rolfsen link. The last
section, section~\ref{sec:relations}, relates cocycle invariants to the triple linking number and the singularity invariant
to the double linking number. We end the article with a number of open questions.

\section*{Acknowledgements}
I would like to thank my mentor, Eva Horvat, for steady help and support at all stages of the creation process of this article.

The author is supported by the Slovenian Research Agency grant P1-0292

\section*{AI anti-declaration}
Artificial intelligence was not used in any capacity in the creation process of this
article. That includes, but is not limited to: article conceptualization, 
proof-writing, proof-checking, example construction, literature search and citing, writing or formatting the article,
and drawing the pictures. 
Any errors, be it mathematical or grammatical, are entirely the author's,
as are any writing quirks.

\section{Preliminaries}
\label{sec:preliminaries}

Throughout this article, let $\Sigma_1, \dots, \Sigma_n$ be closed, connected and oriented surfaces and let 
$\Sigma := \Sigma_1 \sqcup \dots \sqcup \Sigma_n$. We  also denote by $I$ the unit interval $[0,1]$ and by
$i$ and $j$ some elements of the index set $\{1, \dots, n\}$. Abelian groups are written additively. In multisets,
we write the number of appearances of an element as the exponent.

\subsection{Link-homotopy of surfaces}

We begin with the object of study: surface-link maps and link-homotopy.

\begin{definition}[Surface link maps and link-homotopy]
  A \textit{surface link map} is a continuous map $f: \Sigma \to \R^4$ such that $f(\Sigma_i) \cap f(\Sigma_j) = \emptyset$ for all $i \neq j$.

  Two surface link maps $f,g: \Sigma \to \R^4$ are said to be \textit{link-homotopic} if they are homotopic through surface link maps, meaning
  that there exists a homotopy $H: \Sigma \times I \to \R^4$ such that $H_0 =f$, $H_1 =g$ and $H_t(\Sigma_i) \cap H_t(\Sigma_j) = \emptyset$
  for all $i\neq j$ and $t \in I$.
\end{definition}

As defined, surface link maps need not satisfy any smoothness condition. However,
given a surface link map $f: \Sigma \to \R^4$,
the classical Whitney immersion theorem (theorem~$6$ of~\cite{Whitney}) tells us that $f$ is $\epsilon$-close to some
immersion $\tilde{f}: \Sigma \to \R^4$ with only finitely many singularities, all of which are double points.
Taking
$$\epsilon = \frac{\min_{i \neq j}( d(f(\Sigma_i), f(\Sigma_j))) }{3},$$ 
the straight-line homotopy between $f$ and $\tilde{f}$ is in fact a link-homotopy, proving the following well-known fact:

\begin{proposition}
  Every surface link map is link-homotopic to an immersion with only finitely many singularities, 
  all of which are transverse self-intersecting double points.
\end{proposition}

The study of surface link maps up to link-homotopy therefore reduces to the study of immersions of surfaces into $\R^4$
up to link-homotopy. From here on out we shall assume that $f: \Sigma \looparrowright \R^4$ is a smooth immersion (or embedding) whose
finitely many singularities are all transverse self-intersecting double points.
When the context won't allow for ambiguity, we will also regularly conflate $f(\Sigma)$ with $\Sigma$ itself and
just call $\Sigma$ a \textit{(self-intersecting) immersed surface-link} in $\R^4$.

\subsection{Broken surface diagrams}

Broken surface diagrams allow for a diagrammatic treatment of knotted surfaces. They were first defined 
for embeddings $\Sigma \hookrightarrow \R^4$ by Roseman in~\cite{Roseman}, and the definition was expanded to immersions by
Audoux, Meilhan and Wagner in~\cite{Audoux_Meilhan_Wagner}.
The standard introduction to the topic, with awe-inspiring drawings, is the textbook~\cite{Carter_Saito_1}, written by Carter and Saito.

\begin{definition}[Broken surface diagram]
  Let $f: \Sigma \looparrowright \R^4$ be an immersion. Up to slight perturbation, we can assume that the projection $\pi: \R^4 \to \R^3$
  onto the first three components is generic on $f(\Sigma)$, meaning that for each point $x \in f(\Sigma)$, there exists an open neighbourhood
  $N(y) \subset \R^3$ of $y = \pi(x)$, such that the pair $(N(y), \pi(f(\Sigma)) \cap N(y))$ is diffeomorphic to one of:
  \begin{enumerate}[label=(\emph{\alph*})]
    \item $(\B^3, \{(x,y,z) \in \B^3 \mid z=0\})$, in which case we call $y$ a \textit{regular point},
    \item $(\B^3, \{(x,y,z) \in \B^3 \mid z=0 \vee y=0\})$, where $x$ is not a singular point of $f$, in which case we call $y$ a \textit{double point},
    \item $(\B^3, \{(x,y,z) \in \B^3 \mid z=0 \vee y=0\})$, where $x$ is a singular point of $f$, in which case we call $y$ a \textit{singular point},
    \item $(\B^3, \{(x,y,z) \in \B^3 \mid z=0 \vee y=0 \vee x=0\})$, in which case we call $y$ a \textit{triple point},
    \item $(\B^3, \{(x^2,y,xy) \in \B^3 \mid x,y \in  (-1,1)\})$, in which case we call $y$ a \textit{branch point},
  \end{enumerate}
  where $\B^3$ is the standard unit open ball in $\R^3$ and the diffeomorphism maps $y$ to the origin $(0,0,0)$. Note that the singular, triple and branch points
  all form finite (and therefore isolated) sets contained within the closure of the set of double points, which is a $1$-dimensional manifold without boundary
  embedded in $\R^3$.
  For each double point $y$ of $\pi \circ f$, we can distinguish the two sheets intersecting in $N(y)$ by the
  height of their preimages under $\pi$, taken to be the projection onto
  the final component of $\R^4$. We can then delete small parts of the lower sheets around each double point of $\pi \circ f$ in a globally consistent way, 
  obtaining a surface $D$ with boundary immersed (but not properly immersed) in
  $\R^3$, whose only multiple points are the singular points.
  We call $D$ a \textit{broken surface diagram} for $f$ 
  (or for $\Sigma$ when it is clear that we in fact mean $f(\Sigma)$). The local models
  of the types of points listed above are depicted on figure~\ref{fig:broken_surface_diagrams}.
  In all subsequent diagrams, we mark singular points
  with small pink dots.

  Note that $\Sigma_1, \dots, \Sigma_n$ were presumed to be oriented, meaning we have an orientation of $f(\Sigma)$ in
  $\R^4$, which further induces an orientation of $D$ in $\R^3$. We mark this orientation on $D$
  by assigning a \textit{normal vector} to each sheet in a globally coherent way.

  \begin{figure}[ht]
    \centering
    \includegraphics[width =\linewidth]{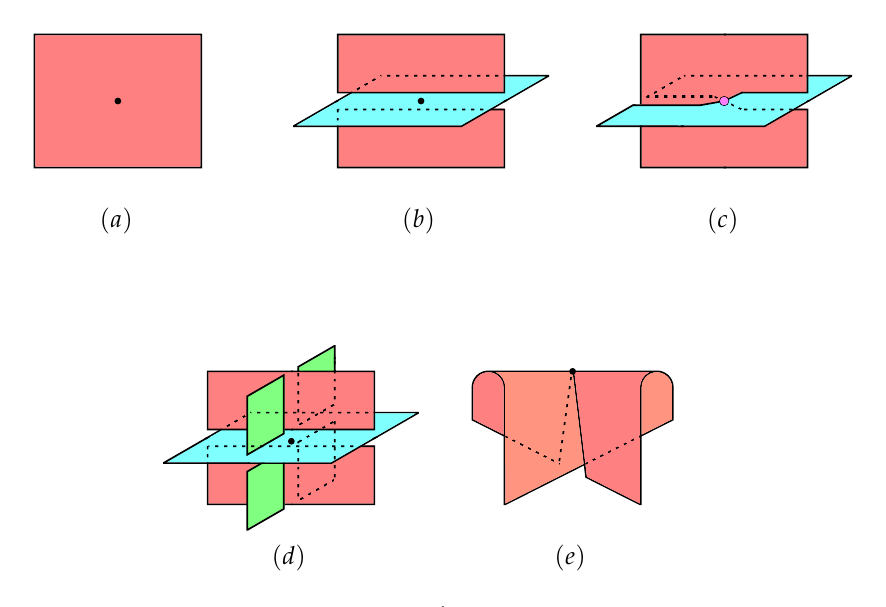}
    \caption{Local models of broken surface diagrams.}
    \label{fig:broken_surface_diagrams}
  \end{figure}
\end{definition}

Broken surface diagrams can be understood as higher dimensional analogues of classical link diagrams. In that setting, it is well known that
two diagrams represent ambient isotopic links exactly when their diagrams are connected by a finite series of planar isotopies and the three Reidemeister moves.
Similarly, Roseman presented a set of seven moves for broken surface diagrams, now known as the Roseman moves, that combinatorially describe ambient isotopy of embedded
surfaces. Audoux, Meilhan and Wagner later defined three additional moves that describe the combinatorics of ambient isotopy and link-homotopy of 
immersed surfaces.

\begin{theorem}[Theorem~1 in~\cite{Roseman} and proposition~2.4 in~\cite{Audoux_Meilhan_Wagner}]
  \label{thm:roseman_moves}
  Two broken surface diagrams represent ambient isotopic immersed surface-links in $\R^4$ if and only if they are connected by a finite sequence of Roseman moves
  $(a) - (h)$ (and ambient isotopies of the diagram), and they represent link-homotopic immersed surface-links in $\R^4$ if and only if they are connected by a finite sequence of Roseman moves
  $(a)- (j)$ (and ambient isotopies of the diagram), all depicted in figure~\ref{fig:roseman_moves}.
  
  \begin{figure}[ht]
    \centering
    \includegraphics[width =\linewidth]{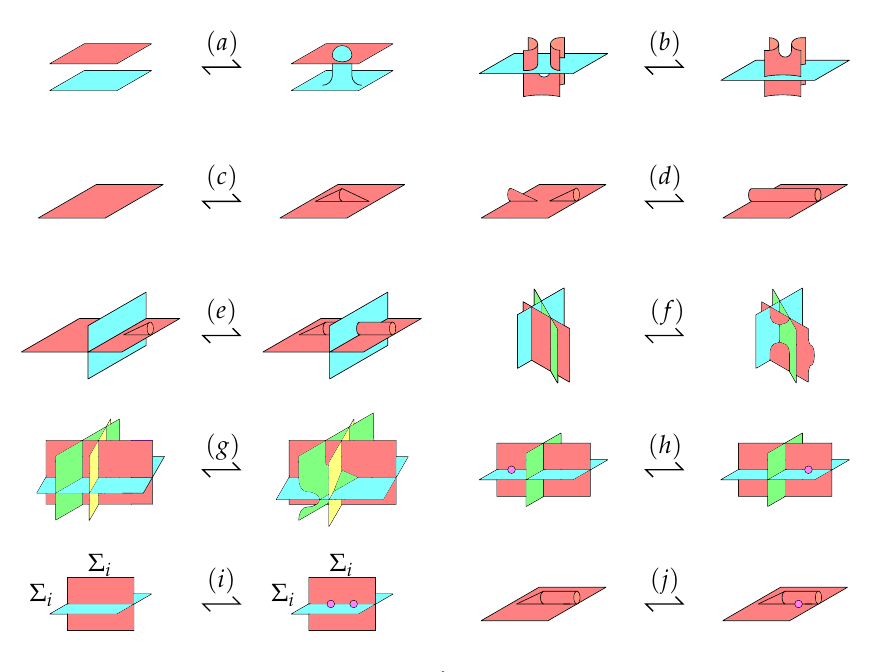}
    \caption{Roseman moves.}
    \label{fig:roseman_moves}
  \end{figure}
\end{theorem}

\begin{remark}
  Figure~\ref{fig:roseman_moves} omits the over/under information around intersections of sheets, illustrating the moves
  on the image of a generic projection of $f(\Sigma)$ to $\R^3$ instead. We may perform these moves
  on broken surface diagrams hailing from such a projection as long as the over/under information is chosen in a globally consistent way.
  Similarly, figure~\ref{fig:roseman_moves} in fact depicts unoriented versions of the Roseman moves. In our case, we additionally
  require that the sequence of Roseman moves respects the given orientations on our immersed surface-links.
\end{remark}

\begin{remark}
  It was shown by Yashiro in~\cite{Yashiro} that not all the Roseman moves $(a) - (h)$ are necessary. Specifically, move
  $(d)$ can be realized by a sequence of the remaining six. In~\cite{Kawamura}, Kawamura then showed that move $(c)$ may
  also be realized by the remaining six, and that the other moves are all mutually independent.
\end{remark}

\subsection{Quandles}
The last ingredient we shall need are quandles.
\begin{definition}[Quandle]
  \label{def:quandle}
  A \textit{quandle}  is a set $X$ equipped with a binary operation $\tl: X \times X \to X$ satisfying
  \begin{enumerate}
    \item[(I):] $x\tl x = x$ for all $x \in X$,
    \item[(II):] the map $\tl x: y \mapsto y \tl x$ is a bijection $X \to X$ for all $x \in X$ and
    \item[(III):] $(x \tl y) \tl z = (x \tl z) \tl (y \tl z)$ for all $x,y,z \in X$.
  \end{enumerate}

  A \textit{quandle homomorphism} $f: X_1 \to X_2$ between two quandles $(X_1, \tl_1)$ and $(X_2, \tl_2)$ is a mapping
  such that $f(x \tl_1 y) = f(x) \tl_2 f(y)$ for all $x,y \in X_1$. A bijective quandle homomorphism is called
  a \textit{quandle isomorphism}.
\end{definition}

\begin{remark}
  \label{rmk:ax2}
  Axiom (II) of definition~\ref{def:quandle} is equivalent to the existence of a second operation $\tr: X \times X \to X$ satisfying
  axioms (I) and (III) such that $(x \tl y) \tr y = x = (x \tr y) \tl y$ for all $x,y \in X$.
\end{remark}

Like groups, quandles may admit finite presentations with generators and relations.

\begin{definition}[Quandle presentation]
  Let $X$ be a quandle. An equivalence relation $\sim$ on $X$ is a \textit{congruence} if $a \sim b$ and $c \sim d$
  implies $a \tl c \sim b \tl d$ and $a \tr c \sim b \tr d$ for all $a,b,c,d \in X$ (where $\tr$ is defined in remark~\ref{rmk:ax2}). 
  If $\sim$ is a congruence, then the quotient set
  $\tfrac{X}{\sim}$ inherits a well-defined quandle structure from $X$.

  Given a finite set $S$, we define the \textit{free quandle} $X_S$ over $S$ as the set $S \times F(S)$, where $F(S)$ is the
  free group over $S$, along with the operation $(a, w) \tl (b, z) = (a, w \overline{z}bz)$ and modulo the
  equivalence relation $\sim$, defined by 
  $$(a,w) \sim (b,z) \iff a = b \wedge z = a^k w \text{ for some } k \in \Z. $$
  For a set $R \subset X_S \times X_S$, we may then define
  the quandle $\langle S \mid R \rangle$ as the quotient $\tfrac{X_S}{\sim_R}$, 
  where $\sim_R$ is the finest congruence
  on $X_S$ that contains $R$. We say $\langle S \mid R \rangle$ is a \textit{presentation} for $X$ if there exists
  a quandle isomorphism between $X$ and $\langle S \mid R \rangle$. We ordinarily write $x = y$ instead of $(x,y) \in R$.
\end{definition}

In their respective papers~\cite{Joyce} and~\cite{Matveev}, 
Joyce and Matveev defined a quandle associated to a classical link, called
the fundamental quandle, and showed
that its isomorphism type was invariant under ambient isotopy (a rather strong one at that). 
In~\cite{Fenn_Rourke}, Fenn and Rourke generalized
the notion, obtaining a topological construction yielding an ambient isotopy invariant quandle for any
codimension two embedding of manifolds. Since we will work only with presentations, we restrict to a diagrammatical definition
of the fundamental quandle. This allows us to extend the definition to immersions, as was done by
Jab{\l}onowski when defining colouring invariants in~\cite{Jablonowski}
(note that those invariants were defined in terms of marked vertex diagrams).

\begin{definition}[Fundamental quandle]
  Let $D$ be a broken surface diagram of an immersed surface-link $\Sigma$. The \textit{fundamental quandle}
  of $\Sigma$ is a quandle $X(D)$, whose presentation
  is obtained by assigning a generator to each sheet of $D$ and assigning relations $(a)$ to each double point curve
  and relations $(b)$ to each singular point of $D$, as in figure~\ref{fig:fund_quandle}. Note that the orientation of $\Sigma$
  plays an essential part in defining these relations.

  \begin{figure}[ht]
    \centering
    \includegraphics[width =0.8\linewidth]{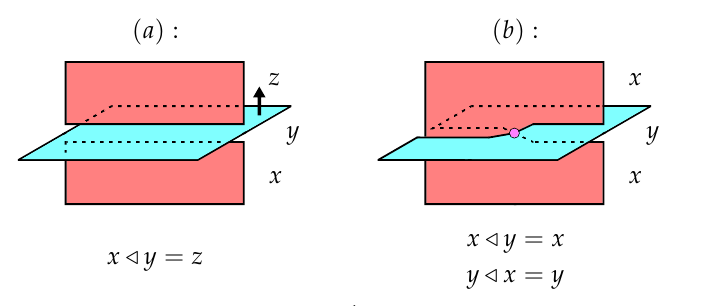}
    \caption{Relations of the fundamental quandle.}
    \label{fig:fund_quandle}
  \end{figure}
  
\end{definition}

The fundamental quandle itself is a powerful, albeit unwieldy invariant, being difficult to compare. However, it does
allow us to define a number of more computable invariants. The simplest of these are quandle colouring invariants.

\begin{definition}[Quandle colouring invariants]
  Let $D$ be a  broken surface diagram of $\Sigma$ and let $X$ be an arbitrary finite quandle.
  We denote by $\col_X(D)$ the set of colourings of sheets of $D$ with elements of $X$ such that the colours
  around double point curves and singular points
  satisfy the relations depicted on figure~\ref{fig:fund_quandle}.
  Note that $\col_X(D)$ is in bijection with the set of quandle homomorphisms $X(D) \to X$. 
  Its cardinality $\#\col_X{(\Sigma)}$ is invariant under ambient isotopy and is called the \textit{colouring invariant}
  of $\Sigma$ by $X$.
\end{definition}

In~\cite{Carter_Jelsovsky_Kamada_Langford_Saito}, Carter, Jelsovsky, Kamada, Langford and Saito adapted the
earlier notion of rack (co)homology of Fenn, Rourke and Sanderson~\cite{Fenn_Rourke_Sanderson}
to define a more refined family of invariants called the cocycle invariants. 
In the interest of brevity, we do not give the full definition of quandle cohomology, focusing instead only
on what is necessary to define the invariants. For a complete treatment, we suggest either the original
article or the textbook~\cite{Carter_Kamada_Saito_2} by Carter, Kamada and Saito.

\begin{definition}[Quandle $3$-cocycles]
  Let $X$ be a quandle and let $G$ be an abelian group. A mapping $\theta: X \times X \times X \to G$ is called a 
  \textit{quandle $3$-cocycle}, denoted $\theta \in Z^3_Q(X;G)$, if it satisfies
  \begin{itemize}
    \item {
      for all $x,y,z,w \in X$ we have that
      \begin{align*}
        \theta(x,z,w) &+ \theta(x \tl z, y \tl z, w) + \theta(x,y,z)= \\
        &=\theta(x \tl y, z, w) + \theta(x,y,w) + \theta(x\tl w, y \tl w, z \tl w),
      \end{align*}
      and
    }
    \item {
      for all $x,y \in X$ we have that
      $\theta(x,x,w) = 0 = \theta(x,y,y)$.
    }
  \end{itemize}
\end{definition}

Next, we introduce some
terminology pertaining to the triple points of a broken surface diagram.

\begin{definition}[Triple points]
  Let $D$ be a broken surface diagram of $\Sigma$ and let $\tau$ be a triple point. Notice that the seven sheets
  around $\tau$ can be categorized as one \textit{top sheet}, two \textit{middle sheets} and four
  \textit{bottom sheets}, based on the relative height of their preimages under the projection $\pi$, with
  each group sharing their normal vectors.
  The \textit{sign} $\sgn(\tau)$
  of $\tau$ is defined as $+1$ if the ordered triple 
  (normal to the top sheet, normal to the middle sheets, normal to the bottom sheets)
  agrees with the orientation of $\R^3$, and $-1$ otherwise.
  Notice also that $D$ splits a neighbourhood of $\tau$ into eight distinct regions. Among them, there is
  a unique region, which we name the \textit{specified region}, 
  for which all the normal vectors point away (see figure~\ref{fig:triple_point}).

  \begin{figure}[ht]
    \centering
    \includegraphics[width =0.8\linewidth]{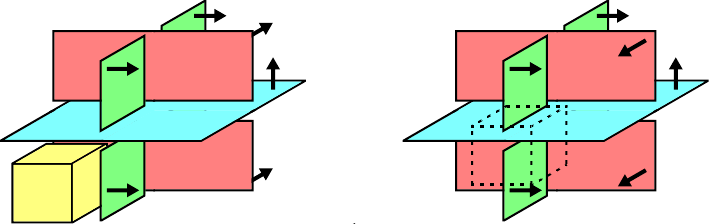}
    \caption{
      Local models of triple points with coloured top sheet (blue), middle sheets (red),
      bottom sheets (green) and specified region (yellow cube). The left triple point has sign $-1$, while the right one has sign $+1$.}
    \label{fig:triple_point}
  \end{figure}
\end{definition}

This allows us to define cocycle invariants.

\begin{definition}[Quandle cocycle invariants]
  Let $X$ be a finite quandle, $G$ an abelian group, and $\theta \in Z^3_Q(X;G)$ a $3$-cocycle. 
  Let $D$ be a broken surface diagram of an embedded surface-link $\Sigma$,
  and $c \in \col_X{(D)}$ a quandle colouring of $D$ with $X$.
  Given a triple point $\tau$, we define the \textit{(Boltzman) weight} of $\tau$ as 
  $B_{\theta}(\tau, c) =   {\sgn(\tau)} \cdot \theta(x,y,z)$, where
  $x$, $y$ and $z$ are the colours of the bottom, middle and top sheets, respectively, which are adjacent to the specified region.
  We can then define the \textit{quandle cocycle invariant} as the multiset
  $$\Phi_{\theta}(\Sigma) := \biggl\{ \hspace{2mm} \sum_{\tau \text{ triple point}}\hspace{-4mm} B_{\theta}(\tau, c) \quad 
  \bigg| \quad c \in \col_X{(D)}  \biggr\}.$$
  It is an invariant of ambient isotopy (see~\cite{Carter_Jelsovsky_Kamada_Langford_Saito}). 
  Note that homologous $3$-cocyles give the same invariant.
\end{definition}

\section{Quandle link-homotopy invariants}
\label{sec:invariants}

\subsection{The reduced quandle}

We start by defining the relevant quotient structure, called the reduced quandle, which was first defined and studied
by Hughes in~\cite{Hughes} as a quandle analogue of Milnor's reduced group~\cite{Milnor} in the classical case.
To do so, we need the notion of the inner automorphism group of a quandle.
\begin{definition}[Quandle inner automorphism group]
  Let $X$ be a quandle. We define the \textit{inner automorphism group} $\inn(X)$ as the subgroup of
  the automorphism group of $X$ generated by the mappings $\tl x$ (from axiom (II) of definition~\ref{def:quandle})
  for all $x \in X$.
\end{definition}
\begin{definition}[Reduced quandle]
  Let $X$ be a quandle. We define the \textit{reduced quandle} $RX$ as the quotient of $X$ by all relations of the
  form
  $x \tl \phi(x) = x $
  for all $x \in Q$ and $\phi \in \inn(X)$.
\end{definition}

The reduced
quandle is in fact a special case of a more general family of quandles, called quasi-trivial quandles,
introduced by Inoue~\cite{Inoue} in order to study link-homotopy quandle cocycle invariants of classical links.

\begin{definition}[Quasi-trivial quandles]
  Let $X$ be a quandle. We say that $X$ is \textit{quasi-trivial} if
  $x \tl \phi(x) = x $
  for all $x \in Q$ and $\phi \in \inn(X)$.
\end{definition}

One can think of the reduced quandle $RQ$ as a quasi-trivialization of the quandle $Q$. This viewpoint will
induce a simple way of constructing quandle link-homotopy invariants of immersed surface-links. 

\begin{figure}[ht]
  \centering
  \includegraphics[width =0.5\linewidth]{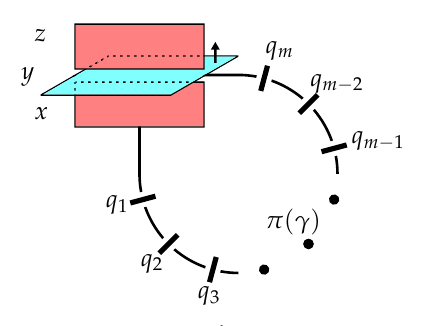}
  \caption{Invariance under move $(i)$.}
  \label{fig:homotopy_invariance}
\end{figure}

We now restate and prove theorem~\ref{thm:reduced_quandle}.
\begin{thm_again}{thm:reduced_quandle}{}
  Let $\Sigma$ be a (self-intersecting) immersed surface-link in $\R^4$ and let $X(\Sigma)$ be its fundamental quandle.
  Then the reduced quandle $RX(\Sigma)$ is a link-homotopy invariant.
\end{thm_again}
\begin{proof}
  To prove $RX(\Sigma)$ is a link-homotopy invariant we prove its invariance under the moves
  $(a)- (j)$ from theorem~\ref{thm:roseman_moves}. These moves change only local parts of the diagram, 
  so we may only look at the generators and relations (obtained from figure~\ref{fig:fund_quandle})
  that these local parts contribute to the whole quandle. As the fundamental quandle itself is already an invariant of ambient isotopy,
  so is the reduced quandle, as its quotient. This gives us invariance of moves $(a) - (h)$. The invariance under
  move $(j)$ is trivial; since a single sheet intersects itself, both sides contribute a generator $x$ and the
  relation $x = x \tl x$.
  What is left is therefore to prove invariance under move $(i)$.

  The argument for the rest of the proof is sketched out on figure~\ref{fig:homotopy_invariance}.
  The relations given by the right-hand side of the move clearly implies the one given by the left-hand side. Conversely,
  because the sheets giving the generators $x$, $y$ and $z$ that appear in the left-hand side of the move belong to the same component $\Sigma_i$, there exists a path
  $\gamma$ on $\Sigma_i$ that connects the sheets. This path can be perturbed so that its image under $\pi$ (where $\pi$ is the projection $\R^4 \to \R^3$ used to obtain
  the diagram)
  misses any triple, branch or singular points. Let $q_1, \dots, q_m$ be the generators assigned to sheets which overcross $\pi(\gamma)$,
  in the order that $\pi(\gamma)$ meets them. By the definition of the relations of the fundamental quandle, we can then write
  $$y = (\tl q_m)^{\epsilon_m} \circ (\tl q_{m-1})^{\epsilon_{m-1}}  \circ \dots \circ (\tl q_2)^{\epsilon_2} \circ (\tl q_1)^{\epsilon_1} (x)$$
  for some $\epsilon_1, \dots, \epsilon_m \in \{-1, 1\}$. Define $\phi = (\tl q_m)^{\epsilon_m} \circ  \dots  \circ (\tl q_1)^{\epsilon_1} \in \inn(X)$.
  Then $y = \phi(x)$ and therefore, in $RX(\Sigma)$: $z = x \tl y = x \tl \phi(x) = x$. The relation $y \tl x = y$ is then 
  obtained by noticing that $x = \phi^{-1}(y)$.
  This concludes the proof of the theorem.
\end{proof}

The following statement is a direct corollary of theorem~\ref{thm:reduced_quandle}:
\begin{corollary}
  Let $\Sigma$ be a (self-intersecting) immersed surface-link in $\R^4$ and let $X$ be a finite quasi-trivial quandle.
  Then $\#\col_X{(\Sigma)}$ is a link-homotopy invariant.
\end{corollary}
\begin{proof}
  As $X$ is quasi-trivial, any homomorphism $X(\Sigma) \to X$ factors through $RX(\Sigma)$
  and each homomorphism $RX(\Sigma) \to X$ lifts uniquely to a homomorphism $X(\Sigma) \to X$. Therefore, since
  $RX(\Sigma)$ is invariant under link-homotopy, so is $\#\col_X{(\Sigma)}$.
\end{proof}

\subsection{Quandle homotopy cocycle invariants}

Next, we tackle the link-homotopy version of quandle cocycle invariants.

\begin{thm_again}{thm:homotopy_cocycles}{}
  Let $\Sigma$ be a (self-intersecting) immersed surface-link in $\R^4$, let $G$ be an abelian group and let $X$ be a finite quasi-trivial quandle. 
  Let $\theta \in Z^3_Q(X;G)$ be a $3$-cocycle
  satisfying $\theta(x, \phi(x), y) = -\theta(\phi(x), x, y)$ and $\theta(y, x, \phi(x)) = -\theta(y, \phi(x), x)$ for every $x,y \in X$ and
  $\phi \in \inn(X)$. Then the cocycle invariant $\Phi_{\theta}(\Sigma)$ is a link-homotopy invariant. 
\end{thm_again}

\begin{figure}[ht]
  \centering
  \includegraphics[width =0.9\linewidth]{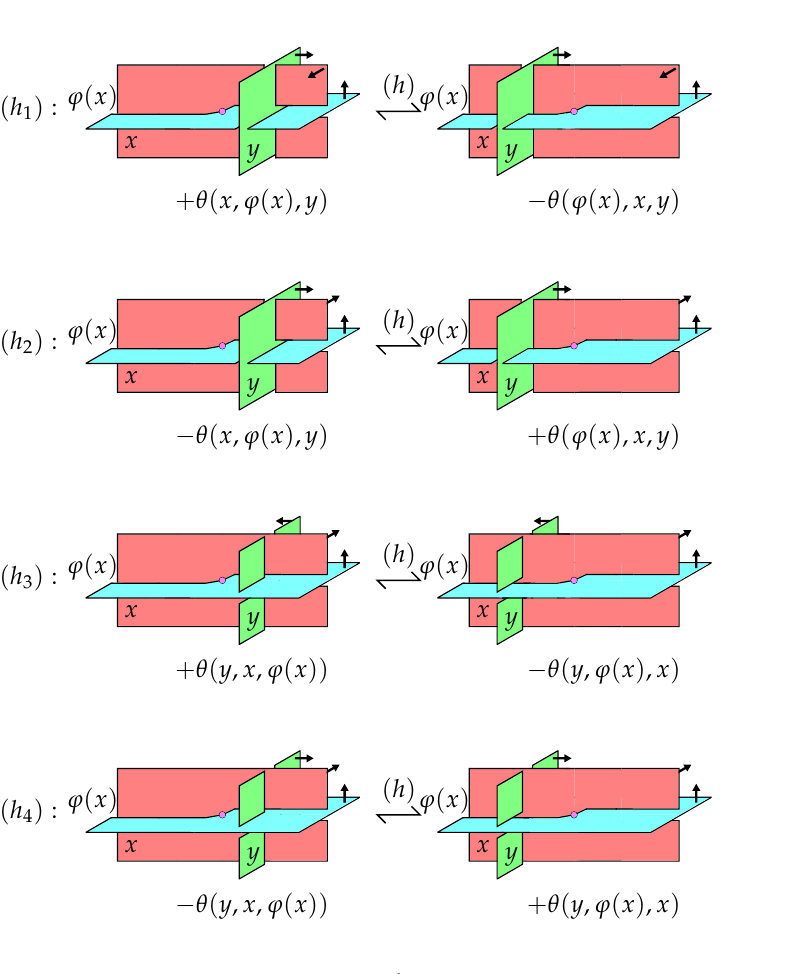}
  \caption{Move $(h)$ and cocycle invariants.}
  \label{fig:homotopy_cocycle}
\end{figure}

\begin{proof}
  We again check invariance under link-homotopy by 
  checking invariance under the Roseman moves $(a) - (j)$ from theorem~\ref{thm:roseman_moves}. Specifically,
  we check that the sum of Boltzman weights of triple points is invariant for each colouring $c$ of $X$. Invariance
  under moves $(a) - (g)$ is classical and was shown in~\cite{Carter_Jelsovsky_Kamada_Langford_Saito}. 
  Moves $(i)$ and $(j)$ only change local parts of the diagram
  away from triple points, and as $X$ is quasi-trivial, they do not affect the colouring outside a small neighbourhood
  in which the move is performed, 
  so they do not influence the cocycle invariants. What remains is therefore move $(h)$.
  
  Figure~\ref{fig:homotopy_cocycle} shows all four possible Roseman moves of type $(h)$ with specified ov\-er/und\-er information and orientation, along with the contribution
  to the cocycle invariant of the relevant triple points before and after the move. Here, we make use of the fact that the two sheets that intersect in the singular point
  belong to the same component of $\Sigma$, so if one of them is coloured by a quandle element $x$, the colour of the other can be expressed as $\phi(x)$ for some
  $\phi \in \inn(X)$, same as in the proof of theorem~\ref{thm:reduced_quandle}. Invariance then follows directly from the additional condition
  imposed on $\theta$.
\end{proof}

\subsection{The quandle singularity invariants}
Finally, we introduce a new family of combinatorially-defined link-homotopy invariants.
They are defined as sums of weights over the singular points of a diagram coloured by a quasi-trivial quandle.
As such, they vanish on embeddings, but may detect link-homotopy classes of immersed surfaces, as we shall see later.
Let us first recall how the sign of a singular point is defined:
\begin{definition}[Sign of a singular point]
  Let $\Sigma$ be an immersed surface-link and let $\sigma$ be a singular point. 
  Since the two sheets meeting in $\sigma$ intersect transversely, the union of the bases of their tangent spaces
  at $\sigma$ form a basis of the (tangent space of the) ambient space $\R^4$. We define the \textit{sign} $\sgn(\sigma)$
  of $\sigma$ as $+1$ if the orientation of this basis matches the given orientation of $\R^4$, and $-1$ otherwise.
\end{definition}

Signs of singular points allow for a natural definition of a state-sum invariant.

\begin{definition}[Quandle singularity invariant]
  Let $\Sigma$ be a (self-intersecting) immersed surface-link in $\R^4$, let $G$ be an abelian group and let $X$ be a finite quasi-trivial quandle.
  Let $D$ be a broken surface diagram of $\Sigma$,
  and $c \in \col_X{(D)}$ a quandle colouring of $D$ with $X$.
  Furthermore, let $\rho$ be a mapping $X \times X \to G$ such that
  \begin{itemize}
    \item $\rho(x,x) = 0$ for all $x \in X$,
    \item $\rho(x,y) = \rho(y,x)$ for all $x,y \in X$ and
    \item $\rho(x,y) = \rho(\phi(x), \phi(y))$ for all $x,y \in X$ and $\phi \in \inn(X)$.
  \end{itemize}
  Given a singular point $\sigma$, we define its weight as $ B_{\rho}(\sigma, c) = \sgn(\sigma) \rho(x,y)$, where
  $x$ and $y$ are the colours of the two sheets meeting in $\sigma$. Note that the second condition imposed
  on $\rho$ ensures that the weight is well-defined no matter the order of the sheets/colours.
  We then define the \textit{quandle singularity invariant} of the $i$-th component of $\Sigma$ as the multiset
  $$\Psi_{\rho}(\Sigma_i) := \biggl\{ \hspace{2mm} \sum_{\sigma \in \Sigma_i \text{ singular point}}\hspace{-4mm} B_{\rho}(\sigma, c) \quad 
  \bigg| \quad c \in \col_X{(D)}  \biggr\}.$$
\end{definition}

\begin{thm_again}{thm:singularity_invariants}{}
  The quandle singularity invariant $\Psi_{\rho}(\Sigma_i)$ is a link-homotopy invariant.
\end{thm_again}

\begin{figure}[ht]
  \centering
  \includegraphics[width =\linewidth]{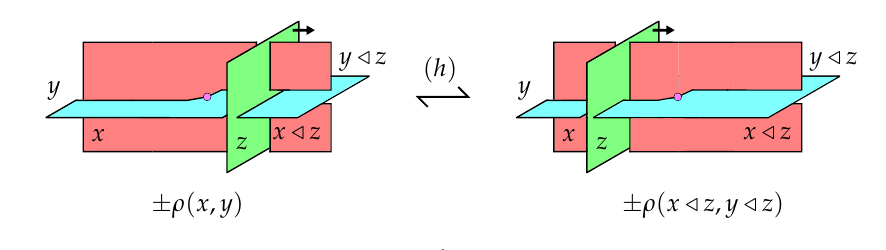}
  \caption{Move $(h)$ and singularity invariants.}
  \label{fig:singularity_invariant}
\end{figure}

\begin{proof}
  As before, we check the invariance of $\Psi$ under the moves from theorem~\ref{thm:roseman_moves}.
  Specifically, we check that the sum of weights of singular points is invariant for each colouring $c$ of $X$.
  Because $X$ was presumed to be quasi-trivial, none of the moves change the colouring $c$ outside
  the small neighbourhood where the move is performed. As moves $(a) - (g)$ don't involve singular points,
  invariance under them is trivial.

  The two singular points added or removed by move $(i)$ are of opposite sign, and they lie on the same two sheets,
  meaning that their contributions to the sum cancels out, therefore move $(i)$ doesn't affect our invariant.
  Similarly, move $(j)$ adds a single singular point, but the two sheets meeting in it are one and the same.
  Because $\rho(x,x) =0$ for all $x \in X$, it follows that the sum is invariant under move $(j)$.

  Finally, the effect of move $(h)$ is depicted on figure~\ref{fig:singularity_invariant} (other variations of the move don't change
  the invariant). Because $\rho(x,y) = \rho(\phi(x), \phi(y))$ for all $x,y \in X$ and $\phi \in \inn(X)$, this move
  also doesn't change the sum total, proving invariance.
\end{proof}

\begin{remark}
  Although the proofs of theorems~\ref{thm:reduced_quandle}, 
  \ref{thm:homotopy_cocycles} and~\ref{thm:singularity_invariants} 
  use broken surface diagrams, the statements themselves are entirely general,
  allowing us to work with any other diagrammatic theory just as well.
\end{remark}

\subsection{A note on biquandles}
Biquandles are a generalization of quandles introduced by Fenn, Jordan-Santana and Kauffman in~\cite{Fenn_Jordan-Santana_Kauffman}.
They are a set with two binary operations (usually written $\underline{\tl}$ and $\overline{\tl}$) satisfying quandle-like conditions.
In fact, one recovers a quandle structure if one of these operations is taken to be trivial 
(meaning, for instance, $x\overline{\tl} y = x$ for all $x,y \in X$). Inoue's study~\cite{Inoue} of link-homotopy quandle cocycle invariants
of classical links was pursued further by Elhamdadi, Liu and Nelson~\cite{Elhamdadi_Liu_Nelson}, who expanded
the invariants to link-homotopy biquandle cocycle invariants of classical links.
In the setting of knotted surfaces, they were first applied as colouring invariants
by Carter, Elhamdadi and Saito in~\cite{Carter_Elhamdadi_Saito}. In~\cite{Kamada_Kawauchi_Kim_Lee}, Kamada, Kawauchi, Kim and Lee
defined biquandle cohomology and biquandle cocycle invariants, and in a recent preprint~\cite{Jablonowski_2}, Jab{\l}onowski
generalized the construction of cocycle invariants to obtain invariants of immersed surface-links.

Given an immersed surface $\Sigma$ in $\R^4$, one can define biquandle analogues of our results by defining that
a biquandle $X$ is \textit{quasi-trivial} if $x \underline{\tl} \phi(x) = x \overline{\tl} \phi(x)$ for all
$x \in X$ and $\phi \in CG := \langle \underline{\tl}y, \overline{\tl}y \mid y \in X\rangle \subset \sym(X)$,
and by defining the \textit{reduced fundamental biquandle} 
as the quotient of the fundamental biquandle
by these relations. Like in the quandle case, this turns out to be a link-homotopy invariant (with the proof
of this statement being more or less identical as the proof of theorem~\ref{thm:reduced_quandle}), and so any biquandle colouring
invariant
using a quasi-trivial biquandle is also a link-homotopy invariant. 
Moreover, given a quasi-trivial biquandle $X$, an abelian group $G$
and a biquandle $3$-cocycle $\theta \in Z^3_Q(X;G)$ satisfying 
$\theta(x,\phi(x),y) = - \theta(\phi(x),x,y)$ and $\theta(y,x,\phi(x)) = - \theta(y,\phi(x),x)$
for all $x,y \in X$ and $\phi \in CG$, the biquandle cocycle invariant $\Phi_{\theta}(\Sigma)$ is
a link-homotopy invariant. This generalizes theorems~\ref{thm:reduced_quandle} and~\ref{thm:homotopy_cocycles}, as
we may recover them by taking one of the operations to be trivial. Similarly,
the singularity invariants extend naturally to biquandles.

\begin{remark}
  The additional condition imposed on the biquandle cocycle is the same as the one used
  by Jab{\l}onowski in~\cite{Jablonowski_2}, with the only difference being the way it is presented 
  (in our case, the two sheets intersecting in a singular point always belong to the same component of $\Sigma$, whereas
  Jab{\l}onowski dealt with the more general case of immersed surfaces where that might not be the case).
\end{remark}

\section{An example}
\label{sec:example}

We demonstrate two different novel ways of showing the
famous fact that the Fenn-Rolfsen link (denoted $\FR$) from~\cite{Fenn_Rolfsen} is not link-homotopically trivial.

\begin{figure}
  \centering
  \includegraphics[width=\linewidth]{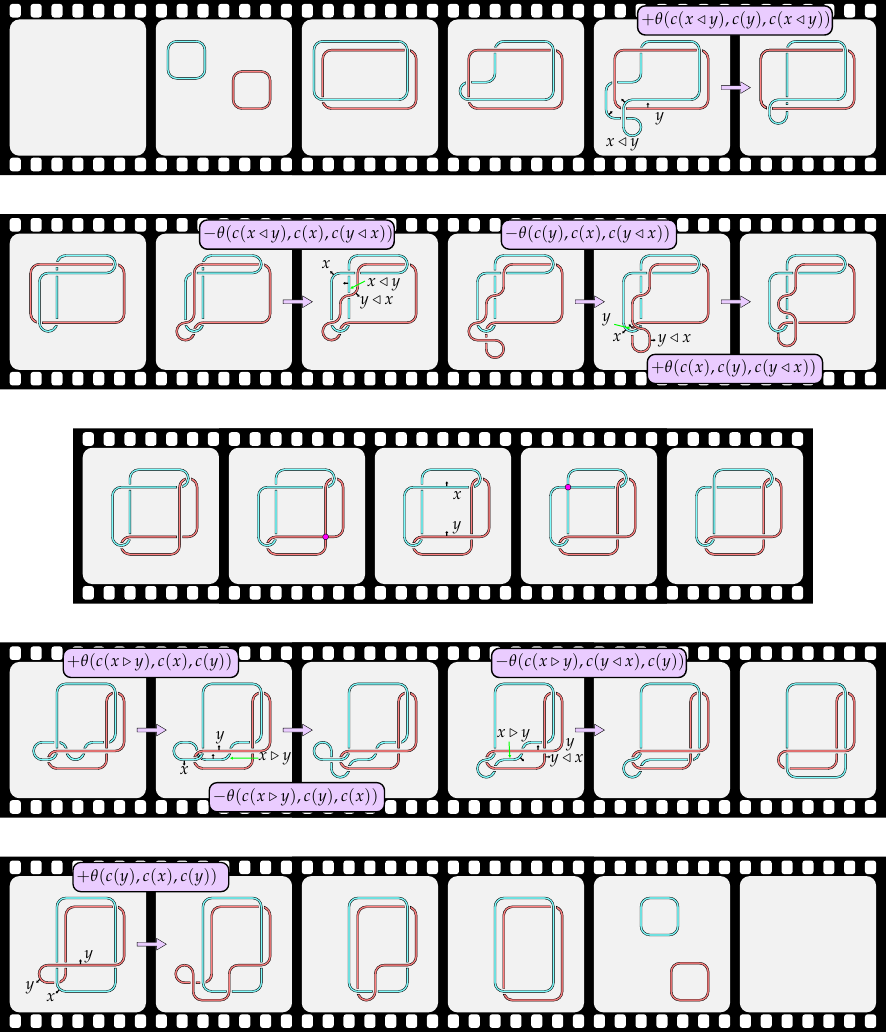}
  \caption{The motion picture of the Fenn-Rolfsen link with marked triple points.}
  \label{fig:fenn_rolfsen}
\end{figure}

Figure~\ref{fig:fenn_rolfsen} depicts $\FR$ using a motion picture; 
assuming that the projection $\pi: \R^4 \to \R$ onto the last coordinate is Morse on $\FR \subset \R^4$,
we describe $\FR$ by the sequence of fibres (called frames) $\{(\pi^{-1}(t), (\pi|_{\FR})^{-1}(t))\}_{t \in \R}$, which are classical links for
all but finitely many critical values of $\pi|_{\FR}$, where a handle addition or a self-intersection occurs. We depict only a finite number
of frames, presuming that the surface behaves nicely in between.

By a direct computation, the fundamental quandle of the Fenn-Rolfsen link has the presentation
\begin{small}
  $$X(\FR) \cong \langle x,y \mid x \tl (x \tl y) = x, y \tl (y \tl x) = y, x \tl y = (x \tl y) \tl x, y \tl x = (y \tl x) \tl y\rangle.$$
\end{small}
The generators are quandle elements assigned to the two sheets depicted in the middle column of the middle row of figure~\ref{fig:fenn_rolfsen}.
Let $X$ be a finite quasi-trivial quandle.
Recall that we may interpret quandle colourings $\col_X(D)$ of a diagram $D$ of $\FR$ as homomorphisms $X(\FR) \to X$, which are defined
by the images of the generators $x$ and $y$. Given such a colouring $c$, an abelian group $G$ and an arbitrary quandle $3$-cocycle $\theta \in Z_Q^3(X;G)$,
we can compute an element of the quandle cocycle invariant $\Phi_{\theta}(\FR)$ by summing the Boltzman weights of the triple points. These triple points
lie between every two consecutive frames related by the third Reidemeister move, and are marked by lilac arrows on figure~\ref{fig:fenn_rolfsen},
with their Boltzman weights written in boxes next to them. We can therefore see that the quandle cocycle invariant $\Phi_{\theta}(\FR)$ consists
of elements of the form
\begin{center}
  \begin{align*}
    &+\theta(c(x\tl y),c(y),c(x\tl y)) 
    &&-\theta(c(x\tl y),c(x),c(y\tl x)) \\
    &-\theta(c(y),c(x),c(y\tl x)) 
    &&+\theta(c(x),c(y),c(y\tl x))\\
    &+\theta(c(x\tr y),c(x),c(y))
    &&-\theta(c(x\tr y),c(y),c(x))\\
    &-\theta(c(x\tr y),c(y\tl x),c(y))
    &&+\theta(c(y),c(x),c(y)),
  \end{align*}
\end{center}
ranging over all possible quandle homomorphisms $c: X(\FR) \to X$.  This formula was in fact
already given by Jab{\l}onowski in~\cite{Jablonowski_2}.
However, we found the computation illustrative enough to be worth discussing in full detail.

Now take the dihedral quandle $R_4$, that being the set $\{0,1,2,3\}$
endowed with the quandle operation $$x \tl y = 2y - x \mod 4.$$
Table~\ref{tab:quandle} shows the Cayley table for $R_4$.

\begin{table}[ht]
  \centering
  \begin{tabular}{c | c c c c }
    $\tl$  & 0&1&2&3\\
    \hline
    0&0&2&0&2\\
    1&3&1&3&1\\
    2&2&0&2&0\\
    3&1&3&1&3\\
  \end{tabular}
  \caption{Cayley table for quasi-trivial quandle $X$.}
  \label{tab:quandle}
\end{table}

Notice that $\inn(R_4)$ partitions $R_4$ into two orbits:
$\{0,2\}$ and $\{1,3\}$. It is then easy to check that $x \tl y =x$ for any $x$ and $y$ belonging to the same orbit, 
meaning that $R_4$ is quasi-trivial. Next, define the mapping
\begin{align*}
  \theta: R_4 \times R_4 \times R_4 &\to \Z,\\
  \theta(x,y,z) = 
   &\chi_{(0,1,0)}(x,y,z) + \chi_{(0,3,0)}(x,y,z)\\
  +&\chi_{(1,0,1)}(x,y,z) + \chi_{(1,2,1)}(x,y,z)\\
  +&\chi_{(2,1,2)}(x,y,z) + \chi_{(2,3,2)}(x,y,z)\\
  +&\chi_{(3,0,3)}(x,y,z) + \chi_{(3,2,3)}(x,y,z),
\end{align*}
where
$$\chi_{(a,b,c)}(x,y,z) = 
\begin{cases}
  1; & (x,y,z) = (a,b,c),\\
  0; & (x,y,z) \neq (a,b,c).
\end{cases}$$
It is routine to check that $\theta$ is a quandle $3$-cocycle. 
Moreover, notice that we have $\theta(x,y,z) =0$ for any $x$ and $y$ belonging to the same orbit,
or for any $y$ and $z$ belonging to the same orbit. Thus, $\theta$ satisfies the conditions of theorem~\ref{thm:homotopy_cocycles}.
Next, notice that any mapping from $\{x,y\}$ (the generators of $X(\FR)$) to
$R_4$ induces a homomorphism $X(\FR) \to R_4$.
Finally, we can quickly check that given the colouring with $c(x) =0$ and $c(y)=1$, 
we get a non-trivial element $2$ in $\Phi_{\theta}(\FR)$, showing
that $\FR$ is not link-homotopically trivial. If we compute the whole invariant we get
$$\Phi_{\theta}(\FR) = \{0^8, 2^8\}.$$

To demonstrate the non-triviality of the quandle singularity invariant, define a mapping
\begin{align*}
  \rho: R_4 \times R_4&\to \Z,\\
  \rho(x,y) = 
   &\chi_{(2,0)}(x,y) + \chi_{(0,2)}(x,y) +2\chi_{(1,3)}(x,y) +2\chi_{(3,1)}(x,y)
\end{align*}
and check that it satisfies the conditions of theorem~\ref{thm:singularity_invariants}.
Note that the two singularities of $\FR$ have opposite signs.
We may then compute
\begin{align*}
  \Psi_{\rho}(\FR_{1}) &= \bigl\{2^2, 1^2, 0^{12}\bigr\} \quad \text{and}\\
  \Psi_{\rho}(\FR_{2}) &= \bigl\{(-2)^2, (-1)^2, 0^{12}\bigr\},
\end{align*}
once again showing that $\FR$ is not link-homotopically trivial.

\begin{remark}
  As the colouring invariant $\#\col_{R_4}(\FR)$ itself doesn't distinguish the Fenn-Rolfsen link from the trivial $2$-link,
  both the cocycle invariant and the singularity invariant computed above enhance the colouring invariant.
\end{remark}

%
%
%
%
%
%
%

\section{Relations to other invariants}
\label{sec:relations}

\subsection{Triple linking number}
  Let $\Sigma = \Sigma_1 \sqcup \Sigma_2 \sqcup \Sigma_3$ be a $3$-component embedded knotted surface in
  $\R^4$. 
  The \textit{triple linking number} $\tlk(\Sigma_i,\Sigma_j,\Sigma_k)$ is an invariant that can be
  defined combinatorially as the sum of the signs over all triple points whose top sheet belong to $\Sigma_i$,
  middle sheets belong to $\Sigma_j$ and bottom sheets belong to $\Sigma_k$. It was shown in~\cite{Carter_Kamada_Saito_Satoh}
  to classify, along with the double linking number defined by Fenn and Rolfsen in~\cite{Fenn_Rolfsen} (see next subsection), 
  $3$-component embedded surface links up to cobordism. In~\cite{Carter_Jelsovsky_Kamada_Langford_Saito}, 
  it was expressed in terms of quandle cocycle invariants. Explicitly, given
  the trivial $3$-element quandle $X = \{1,2,3\}$ and the $3$-cocycle $\theta \in Z^3_Q(X;\Z)$
  defined by
  $$\theta(x,y,z) = \chi_{(1,2,3)}(x,y,z) =
  \begin{cases}
    1; & (x,y,z)=(1,2,3),\\
    0; & (x,y,z) \neq (1,2,3),
  \end{cases}$$
  the cocycle invariant is of the form
  $$\Phi_{\theta}(\Sigma) = \{a, -a, b, -b, a+b, -a-b, 0^{21}\},$$
  where $a = \tlk(1,2,3)$, $b = \tlk(3,1,2)$ and $(a+b) = \tlk(1,3,2)$. The trivial quandle is naturally quasi-trivial
  and the cocycle $\theta$ clearly satisfies the additional condition required by theorem~\ref{thm:homotopy_cocycles},
  meaning that the triple linking number is a homotopy quandle cocycle invariant and the definition extends naturally to
  immersed surface links.
\subsection{The double linking number}

The double linking number is a classical link-homotopy invariant 
defined in~\cite{Fenn_Rolfsen}. It admits a number of different descriptions and definitions.
The definition we use is from the original article, 
though the wording comes from section~3.4.1 of~\cite{Carter_Kamada_Saito_2}.
\begin{definition}[Linking number]
  Let $f: \S^2_1 \sqcup  \S^2_2 \looparrowright  \R^4$ be a self-intersecting immersion and let
  $\sigma_1, \dots, \sigma_k$ be the singular points lying on the first component $f(\S^2_1)$.
  For each of these singular points $\sigma_l$, let $\sigma_l'$ and $\sigma_l''$ be its
  two preimages in $\S^2_1$ and let $\alpha_l$ be an arc connecting $\sigma_l'$ and $\sigma_l''$
  in $\S^2_1$. We then define the \textit{double linking number} of $\S^2_1$ and $\S^2_2$ as
  $$\dlk(\S^2_1,\S^2_2) = \sum_{l=1}^k \lk(f(\alpha_l), \S^2_2) \mod 2.$$
\end{definition}

We give a formula of expressing the double linking number as a quandle singularity invariant.

\begin{proposition}
  Let $f: \S^2_1 \sqcup  \S^2_2 \looparrowright  \R^4$ be a self-intersecting immersion and
  let $X$ be the quasi trivial quandle over the set $\Z_2 \cup \{\epsilon\}$ with the operation $\tl$ defined by the
  Cayley table on table~\ref{tab:quandle2}.
  \begin{table}[ht]
    \centering
    \begin{tabular}{c | c c c  }
      $\tl$  & 0&1&$\epsilon$\\
      \hline
      0&0&0&1\\
      1&1&1&0\\
      $\epsilon$&$\epsilon$&$\epsilon$&$\epsilon$\\
    \end{tabular}
    \caption{Cayley table for quasi-trivial quandle $X$.}
    \label{tab:quandle2}
  \end{table}

  Define the function
  \begin{align*}
    \rho: X \times X &\to \Z_2,\\
    (x,y) &\mapsto \chi_{(0,1)}(x,y) + \chi_{(1,0)}(x,y)
  \end{align*}
  and notice that it satisfies the conditions of theorem~\ref{thm:singularity_invariants}.
  Then the quandle singularity invariant $\Psi_{\rho}(\S^2_1)$ is a multiset of the form
  $$ \{\dlk(\S^2_1,\S^2_2)^2, 0^{7}\}.$$
\end{proposition}
\begin{proof}
  We start with the observation that any (self-intersecting) immersed two component surface link $\S^2_1 \sqcup  \S^2_2$
  admits at least five colourings with $X$: three mono\-chro\-matic ones,
  where both components are of the same colour, and two colourings where one component is coloured entirely by $0$
  and the other entirely by $1$ (since $0 \tl 1 = 0$ and $1 \tl 0 = 1$) or vice versa. Notice also that these
  are the only possible colourings where neither component is coloured by $\epsilon$, or both are.
  The crux of this proof is showing that we have exactly four other colourings with one component coloured by
  $\{0,1\}$ and the other by $\epsilon$.
  To do so, we lean heavily on the diagrammatic theory
  of banded unlink diagrams. 

  In~\cite{Hughes_Kim_Miller}, Hughes, Kim and Miller showed that an immersed surface (in $\R^4$, though their result is more general)
  admits a description using a banded unlink diagram and
  in~\cite{Jablonowski}, Jab{\l}onowski translated their result to marked vertex diagrams (a similar diagrammatic theory was
  obtained independently by Kamada, Kawauchi, Kim and Lee in~\cite{Kamada_Kawauchi_Kim_Lee2} a number of years prior)
  and described how to recover the quandle colourings of the surface from such a diagram. In this proof, we shall
  work with banded unlink diagrams (wanting to avoid dealing with vertices), but will make implicit use of Jab{\l}onowski's result.

  A banded unlink diagram of our immersed surface is a diagram of an oriented 
  singular classical link $L$ with markings on its singularities
  and bands attached. It is in fact a slice of the immersed surface along a height containing all singular points
  and all $1$-handles, as determined by a self-indexing Morse function. The markings give us a way of
  resolving the singularities (turning them into crossings) in a canonical manner, obtaining a trivial link. 
  We may deform the diagram slightly so that the bands are untwisted and so that they do not
  undercross or overcross any arc 
  (in the same way as one would when defining a marked surface diagram).

  Let $L$ be the link forming such a diagram, let $L_1$ be the sublink of $L$ formed by components belonging to $\S^2_1$
  and let $L_2$ be those belonging to $\S^2_2$. 
  Notice the following: in a colouring with $X$, the colour of
  an arc cannot change when undercrossing an arc of the same component, or when passing through a singular point, as
  $X$ is quasi-trivial. In particular, the colour of an arc can only change when it is coloured by either $0$ or $1$
  and when it underpasses an arc (necessarily of a different component) that is coloured by $\epsilon$.
  Colour all components of $L_2$ entirely by $\epsilon$, pick a component $K_1$
  of $L_1$ (forget about the rest for now) and pick one of its arcs. 
  Colour it by $0$ and notice that it induces a well-defined colouring of $K_1 \cup L_2$; 
  since the (lower) resolution of $L$ is a trivial link, the linking number of $K_1$ with all components
  of $L_2$ is zero. In particular, the number of crossings where an arc of $K_1$ goes under an arc of a component of $L_2$ is
  even for each component of $L_2$, meaning that as we go around the whole of $K_1$, the colour of the arcs will
  alternate between $0$ and $1$, changing it an even amount of times
  and bringing us back to colour $0$ at the first arc. Now take another component of $L_1$, say $K_2$, that is
  connected to $K_1$ via a band, and colour the arc of $K_2$ to which the band is attached with the same colour
  as the arc of $K_1$ to which the band was attached (in the surface, these arcs belong to the same sheet, since the
  bands were presumed not to intersect anything or twist). Using the same argument as before, the colouring of this arc
  induces a colouring
  of $K_1 \cup K_2 \cup L_2$ (the added crossings between $K_1$ and $K_2$ don't change the colours of arcs of $K_1$). 
  We continue thus along the bands
  on $L_1$ until we've coloured it in its entirety. This then defines a colouring of the whole immersed surface-link, where
  the first component is coloured by $0$ and $1$ and the other by $\epsilon$. Changing the colour of the initial arc or
  switching the roles of the components, we get the last three colourings, to a total of nine. Notice that these are all
  possible colourings.

  To compute the singularity invariant, 
  notice that for seven of these colourings, the first component is coloured monochromatically, giving us a trivial sum. The last two
  are of the form constructed above. For them, we analyse the contribution of each singular point $\sigma$
  separately. Since $\rho$ is valued in $\Z_2$, the sign of $\sigma$ doesn't matter. Let $\gamma$ be a path starting
  in an arc going out from $\sigma$, then following along $L$, respecting orientation, possibly passing over some bands,
  until returning to $\sigma$
  on the arc not directly across the one it started from. This path defines a loop $\gamma$ on $\S^2_1$ starting and ending
  in the two preimages of $\sigma$, exactly as was needed in the definition of the double linking number. 
  No matter the colour of the arc that $\gamma$ starts on, every time it underpasses an arc of $L_2$, its colour changes by the
  sign of the crossing, in $\Z_2$. Since the two arcs connected by a band share their colour, and since
  they don't have crossings or twists, the difference between the colours of the arcs that $\gamma$ starts and ends with 
  is exactly the linking number $\lk(\gamma, \S^2_2)$ modulo two. Summing over all critical points, this colouring gives us an element
  $\dlk(\S^2_1, \S^2_2)$ in $\Psi_{\rho}(S^2_1)$. Since we have two such colourings, we may conclude that
  $$\Psi_{\rho}(S^2_1) =  \{\dlk(\S^2_1,\S^2_2)^2, 0^{7}\}.$$
\end{proof}

\section*{Open questions}
We end the article with a (non-ordered) list of open questions.
\begin{itemize}
  \item {
    The Kirk invariant~\cite{Kirk} is a natural generalization of the double linking number. The author tried and
    failed expressing it as a singularity invariant (to do so, one would need to colour with an
    appropriate infinite quandle). Is there a connection between the two?
  }
  \item {
    In~\cite{Audoux_Meilhan_Yasuhara}, Audoux, Meilhan and Yasuhara defined the reduced peripheral system
    in order to define Milnor invariants of knotted surfaces. Can the reduced peripheral system be
    recovered by quandles, and is there a connection between the Milnor invariants and the invariants defined here?
    It is not hard to see that the enveloping group of the reduced fundamental quandle is exactly the reduced group, and
    that orbits of the reduced quandle under the inner automorphism group coincide with (conjugacy classes
    of) meridians in the reduced peripheral system. Can you also recover the longitude, perhaps using cohomology classes?
  }
  \item {
    The cocycle invariants have a deep algebraic background of quandle cohomology. The singularity invariants
    are defined purely combinatorially. Can a version of (or something analogous to) quandle cohomology theory
    be defined for the singularity invariants?
  }
  \item {
    Intuitively, the invariants defined here seem particularly ill-suited for obtaining classification results, as
    their combinatorial definitions make it hard to draw deep topological understanding out of them. 
    Could they nevertheless aid in such an endeavour?
  }
\end{itemize}

\printbibliography

\end{document}